\documentclass[12pt]{amsart}

\usepackage{color}
\usepackage{graphicx,graphics}
\usepackage{fullpage,amssymb,amsfonts,amsmath,amstext,amsthm,amscd,enumitem,verbatim}
\usepackage[T1]{fontenc}
\usepackage{hyperref}

\newtheorem{theorem}{Theorem}[section]
\newtheorem{definition}[theorem]{Definition}
\newtheorem{lemma}[theorem]{Lemma}
\newtheorem{proposition}[theorem]{Proposition}
\newtheorem{corollary}[theorem]{Corollary}

\theoremstyle{definition}
\newtheorem{remark}[theorem]{Remark}
\theoremstyle{plain}

\newcommand{\R}{\mathbb{R}}
\newcommand{\N}{\mathbb{N}}
\newcommand{\Sph}{\mathbb{S}}
\newcommand{\F}{\mathcal{F}}
\newcommand{\J}{\mathcal{J}}
\newcommand{\Br}{\mathcal{B}}
\newcommand{\cE}{\mathcal{E}}
\DeclareMathOperator{\cp}{cap}
\DeclareMathOperator{\diam}{diam}
\DeclareMathOperator{\dist}{dist}
\DeclareMathOperator{\id}{id}
\newcommand{\cl}[1]{\overline{#1}}

\numberwithin{equation}{section}

\begin{document}
\date{\today}

\title[Density of repelling periodic points]{Repelling periodic points are dense in the Julia set\\ of a uniformly quasiregular map}
\author{Alastair N.~Fletcher}

\begin{abstract}
Let $f$ be a uniformly quasiregular map of $\Sph^n$, $n\ge2$, of degree at least two. We prove that the repelling periodic points of $f$ are dense in the Julia set $\J(f)$, with no assumption on the branch set $\Br_f$. It was known that every point of $\J(f)$ is a limit of periodic points, and that repelling periodic points are dense when $\J(f)$ is not contained in the closure of the forward orbit of the branch set, or has topological dimension greater than $n-2$. The new ingredient is that rescaling limits of the iterates can be composed, that is, if $g$ is a rescaling limit at $a$ and $h$ is a rescaling limit at a point $c=g(y_0)$, then $h\circ\tau$ is again a rescaling limit at $a$, where $\tau$ is a polynomial type rescaling limit of $g$ at $y_0$. If every rescaling limit were branched over the Julia set, then local indices would double under this operation, and this contradicts a compactness argument. We also obtain that $\Br_f\cap\J(f)$ is nowhere dense in $\J(f)$. Consequences include the density of repelling fixed points in the Julia set of a quasiregular semigroup, chaos in the sense of Devaney on $\J(f)$, and the lower semicontinuity of the Julia set.
\end{abstract}

\maketitle

\section{Introduction and results}

Let $f\colon\Sph^n\to\Sph^n$, $n\ge2$, be uniformly quasiregular (uqr): non-injective, with all iterates $K$-quasiregular for one $K\ge1$. We write $\F(f)$ and $\J(f)$ for the Fatou and Julia sets, $\Br_f$ for the branch set, and $i(x,f)$ for the local index. A fixed point $p$ of an iterate $f^M$ is \emph{repelling} if $f^M$ is injective on a neighbourhood of $p$ and the iterates of the local inverse are defined on a neighbourhood of $p$ and converge to $p$ uniformly there. This is the topological notion, compare \cite{HMM,OP}. The points produced below also have a neighbourhood $V$ on which $f^M$ is injective with $\cl V\subset f^M(V)$.

\begin{theorem}\label{thm:main}
Let $f\colon\Sph^n\to\Sph^n$, $n\ge2$, be uniformly quasiregular of degree at least two. Then the repelling periodic points of $f$ are dense in $\J(f)$.
\end{theorem}

Since repelling periodic points lie in $\J(f)$, it follows that $\J(f)$ is the closure of the set of repelling periodic points. For $n=2$, uniformly quasiregular maps are quasiconformally conjugate to rational maps, see \cite[Chapter 21]{IM}, and for rational maps Theorem~\ref{thm:main} is classical. The content of the theorem is therefore in dimensions $n\ge3$.

\subsection*{Background}
Siebert \cite[Satz 4.3.4]{Si04} proved that every point of $\J(f)$ is a limit of periodic points of $f$, see also \cite[Theorem 1]{OP}. She also proved \cite[Satz 4.3.6]{Si04} that repelling periodic points are dense if $\J(f)$ is not contained in the closure of $\bigcup_{k\ge1}f^k(\Br_{f^k})$. Okuyama and Pankka \cite{OP} weakened this hypothesis, and proved density of repelling periodic points when the topological dimension of $\J(f)$ exceeds $n-2$ and when $n=2$. They also showed that the periodic points can be taken in $\J(f)$ when $\F(f)$ is nonempty and connected. For Cantor Julia sets, the tame case is \cite[Theorem 1.10]{Fl15} and the case of maps of polynomial type is \cite[Theorem 1.1]{FS}. 

The method in \cite{OP} is the one that Schwick \cite{Sch}, Bargmann \cite{Ba}, and Berteloot and Duval \cite{BD} used for holomorphic maps: rescale the iterates at a Julia point $a$ by Zalcman's lemma, and find a fixed point of a high iterate near $a$ from a point where the rescaling limit takes a suitable value. The fixed point is repelling if the rescaling limit is locally injective at that point. In the plane the branch set of the limit is discrete, and when $\dim\J(f)>n-2$ it is too small to contain the preimage of $\J(f)$. In general, what has to be excluded is that the rescaling limits are branched at every point over $\J(f)$.

\begin{definition}\label{def:rl}
Let $a\in\J(f)\cap\R^n$. A \emph{rescaling limit of $f$ at $a$} is a nonconstant map $g\colon\R^n\to\Sph^n$ for which there are $N_j\in\N$, points $a_j\to a$ in $\R^n$ and numbers $r_j\to0^+$ with
\[
f^{N_j}(a_j+r_jy)\ \to\ g(y)\qquad\text{locally uniformly on }\R^n
\]
in the chordal metric.
\end{definition}

For rational maps these limits were studied by Steinmetz \cite{Ste}, who calls them Zalcman functions, and further by Kawahira \cite{Ka}. The definition in \cite{Ste} also asks for bounded spherical derivative, which we do not require.

\begin{theorem}\label{thm:unram}
Let $f$ be as in Theorem~\ref{thm:main}, let $A\subset\J(f)\setminus\{\infty\}$ be a nonempty relatively open subset of $\J(f)$, and let $A_0$ be a dense subset of $A$. Then there are a point $c\in A_0$, a rescaling limit $h$ of $f$ at $c$ and a point $w\in\R^n$ with
\[
h(w)\in A\qquad\text{and}\qquad i(w,h)=1 .
\]
\end{theorem}

\begin{theorem}\label{thm:branch}
Let $f$ be as in Theorem~\ref{thm:main} and write $J=\J(f)$.
\begin{enumerate}[label=\textup{(\alph*)}]
\item $\Br_f\cap J$ is nowhere dense in $J$, and so is $\Br_{f^k}\cap J$ for every $k\ge1$.
\item $J\cap\bigcup_{k\ge1}f^k(\Br_{f^k})$ is a countable union of closed nowhere dense subsets of $J$.
\item There is a dense subset $J_0$ of $J$ such that for every $a\in J_0$ the backward orbit $\bigcup_{m\ge0}f^{-m}(a)$ is dense in $J$ and $i(b,f^m)=1$ whenever $f^m(b)=a$.
\end{enumerate}
\end{theorem}

Part (a) implies in particular that $\J(f)$ is not contained in $\Br_f$. Theorem~\ref{thm:unram}, applied to any set $A$ as in that theorem and with $A_0=A\cap J_0$ for the set $J_0$ of Theorem~\ref{thm:branch}(c), gives a point $c\in\J(f)$ outside $\bigcup_{k\ge1}f^k(\Br_{f^k})$ and a rescaling limit $h$ of $f$ at $c$ which is locally injective at a point of $h^{-1}(\J(f))$. This is the unramification condition (4.1) of Okuyama and Pankka \cite{OP}, and Theorem~\ref{thm:main} then follows from \cite[Lemma 4.2]{OP}, whose proof is the fixed point argument described above. The new point in the proof of Theorem~\ref{thm:main} is therefore that the unramification condition always holds. The setting of \cite{OP} is more general than ours, namely local uniformly quasiregular maps of closed manifolds with essential singularities. We consider maps of $\Sph^n$ only.

Theorem~\ref{thm:main} has several consequences, which are collected in Section~\ref{sec:cons}. We state one of them here because it answers a question left open in \cite{Fl19}. Let $G$ be a quasiregular semigroup on $\Sph^n$, that is, a semigroup under composition of non-injective quasiregular maps of $\Sph^n$, all of which are $K$-quasiregular for a fixed $K\ge1$. Its Julia set $\J(G)$ is the set of points which have no neighbourhood on which $G$ is a normal family.

\begin{corollary}\label{cor:semigroup}
Let $G$ be a quasiregular semigroup on $\Sph^n$, $n\ge2$. Then the repelling fixed points of the elements of $G$ are dense in $\J(G)$, and $\J(G)$ is the closure of the set of these points.
\end{corollary}

For rational semigroups this is due to Hinkkanen and Martin \cite{HM96}, see also \cite{Sta}, and there it is used to show that $\J(G)$ is the closure of the union of the sets $\J(g)$, $g\in G$. In \cite[Proposition 4.4]{Fl19} this last statement is proved for quasiregular semigroups by other means, because the density of repelling periodic points was not available. Corollary~\ref{cor:semigroup} follows from it and Theorem~\ref{thm:main}.

\subsection*{Outline of the proof of Theorem~\ref{thm:unram}}
Suppose that every rescaling limit at every point of $A_0$ has local index at least $2$ at all points of the preimage of $A$. Let $g$ be a rescaling limit at $a\in A_0$ with index at least $2^s$ on $g^{-1}(A)$. Choose $y_0$ with $c=g(y_0)\in A_0$ and a rescaling limit $h=\lim f^{l_j}(c_j+\rho_jw)$ at $c$. Proposition~\ref{prop:tau} shows that $g$ can be rescaled near $y_0$, with the centres $c_j$ and scales $\rho_j$ in the target, to a quasiregular map $\tau$ of $\R^n$ onto $\R^n$. Then $h\circ\tau$ is a rescaling limit at $a$ (Lemma~\ref{lem:comp}), and its index on the preimage of $A$ is at least $2^s\cdot2$, the first factor from $\tau$ and the second from $h$. So the index can be made arbitrarily large, with the dilatation fixed, on the preimage of an infinite set. Lemma~\ref{lem:bounded} shows that this is impossible.

Uniform quasiregularity is used in three places. It gives rescaling limits with a fixed dilatation bound, which is what Lemma~\ref{lem:bounded} needs. The doubling does not increase the dilatation, because $h\circ\tau$ is again a limit of rescaled iterates of $f$. Finally, it is used in Lemma~\ref{lem:repfix}. Proposition~\ref{prop:tau} is not dynamical. In the plane the assumption made at the start of this outline fails for a trivial reason, since the branch set of a rescaling limit is discrete and the preimage of $A$ is not.

The paper is organised as follows. Section~\ref{sec:prelim} gives some preliminary material. Section~\ref{sec:rl} contains the basic facts on rescaling limits and the bounded index lemma. Section~\ref{sec:tau} constructs the maps $\tau$, and Section~\ref{sec:double} proves Theorem~\ref{thm:unram}. Section~\ref{sec:branch} proves Theorem~\ref{thm:branch} and Section~\ref{sec:main} proves Theorem~\ref{thm:main}. Section~\ref{sec:cons} gives the consequences, including Corollary~\ref{cor:semigroup}.

\section{Preliminaries}\label{sec:prelim}

We identify $\Sph^n$ with $\R^n\cup\{\infty\}$ and write $\chi$ for the chordal metric. The Euclidean ball with centre $x$ and radius $r$ is $B(x,r)$, and $S(x,r)$ is its boundary. A map $g\colon D\to\Sph^n$ on a domain $D\subset\R^n$ is $K$-quasiregular if it is continuous and locally, after composition with M\"obius maps in the target, $K$-quasiregular in the usual sense (such maps are also called quasimeromorphic). Nonconstant quasiregular maps are open, discrete and sense preserving, $i(x,g_2\circ g_1)=i(x,g_1)\,i(g_1(x),g_2)$, and $i(x,g)=1$ exactly when $g$ is injective near $x$. The local index is not changed by composition with M\"obius maps. If $B$ is a ball with $\cl B\subset D$ on whose closure $g$ is finite, and $c\in\R^n\setminus g(\partial B)$, then the local degree satisfies
\begin{equation}\label{eq:degsum}
\deg(g,B,c)=\sum_{y\in B\cap g^{-1}(c)}i(y,g),
\end{equation}
see \cite[I.4]{Ri}. We use the degree only for maps which are finite on the closure of the ball in question.

The next lemma is a version, with multiplicities and varying target points, of the Hurwitz-type lemma of Miniowitz \cite[Lemma 2]{Mi}. Compare also \cite[Lemma 2.1]{OP}.

\begin{lemma}[stability of index sums]\label{lem:deg}
Let $\varphi_j,\varphi\colon D\to\Sph^n$ be nonconstant quasiregular maps on a domain $D\subset\R^n$ with $\varphi_j\to\varphi$ locally uniformly in the chordal metric. Let $y\in D$ and let $c_j\to\varphi(y)$ in $\Sph^n$. Let $B$ be a ball centred at $y$ with $\cl B\subset D$ and $\varphi^{-1}(\varphi(y))\cap\cl B=\{y\}$. Then there is $j_0$ such that for $j\ge j_0$ the set $Y_j=B\cap\varphi_j^{-1}(c_j)$ is nonempty and
\[
\sum_{y'\in Y_j}i(y',\varphi_j)=i(y,\varphi).
\]
Moreover $\sup\{|y'-y|:y'\in Y_j\}\to0$ as $j\to\infty$.
\end{lemma}

\begin{proof}
Let $B'\subset B$ be a ball centred at $y$. If there were points $y_j'\in\varphi_j^{-1}(c_j)\cap(\cl B\setminus B')$ for infinitely many $j$, then a subsequence would converge to some $y''\in\cl B\setminus B'$ with $\varphi(y'')=\lim\varphi_j(y_j')=\lim c_j=\varphi(y)$, which is impossible. So $Y_j\subset B'$ for all large $j$. This proves the last statement, and it shows that it suffices to prove the rest of the lemma for one such ball $B'$ in place of $B$.

Choose $B'$ so small that $\varphi(\cl{B'})$ does not contain the point antipodal to $\varphi(y)$. Applying a rotation of $\Sph^n$, which is a chordal isometry and a M\"obius map, to all the maps and to the points $c_j$, we may assume that this antipodal point is $\infty$. Then $\varphi(\cl{B'})$ is a compact subset of $\R^n$. By uniform convergence, for large $j$ the sets $\varphi_j(\cl{B'})$ lie in a fixed compact subset of $\R^n$, on which the chordal and Euclidean metrics are comparable. So $\varphi_j\to\varphi$ uniformly on $\cl{B'}$ in the Euclidean metric, and $c_j\to\varphi(y)$ in $\R^n$.

Let $\epsilon=\dist(\varphi(y),\varphi(\partial B'))>0$. For large $j$ we have $|\varphi_j-\varphi|<\epsilon/2$ on $\cl{B'}$ and $|c_j-\varphi(y)|<\epsilon/2$. The ball $B(\varphi(y),\epsilon)$ misses $\varphi(\partial B')$, so $\deg(\varphi,B',c_j)=\deg(\varphi,B',\varphi(y))=i(y,\varphi)$ by \eqref{eq:degsum}. For $x\in\partial B'$ the segment from $\varphi(x)$ to $\varphi_j(x)$ stays within distance $\epsilon/2$ of $\varphi(x)$, while $|c_j-\varphi(x)|>\epsilon/2$. So the straight line homotopy from $\varphi$ to $\varphi_j$ on $\partial B'$ avoids $c_j$, and $\deg(\varphi_j,B',c_j)=\deg(\varphi,B',c_j)$ by homotopy invariance of the degree. Applying \eqref{eq:degsum} to $\varphi_j$ gives the claim.
\end{proof}

\subsection*{Picard, Montel and Zalcman}
For $n\ge2$ and $K\ge1$ there is an integer $q=q(n,K)$ such that a nonconstant $K$-quasiregular map $\R^n\to\Sph^n$ omits at most $q$ points (Rickman \cite[IV.2]{Ri}), and a family of $K$-quasiregular maps of a domain $D\subset\R^n$ into $\Sph^n$ which all omit the same $q+1$ points is normal (Miniowitz \cite{Mi}). A locally uniform limit of $K$-quasiregular maps $D\to\Sph^n$ is $K$-quasiregular or constant. We also use Zalcman's lemma in the form of Miniowitz \cite{Mi}, \cite[Theorem 19.7.3]{IM}: if a family $\mathcal G$ of $K$-quasiregular maps $D\to\Sph^n$ is not normal at $x_0\in D$, there are $g_k\in\mathcal G$, $x_k\to x_0$ and $r_k\to0^+$ such that $g_k(x_k+r_ky)$ converges locally uniformly on $\R^n$ to a nonconstant $K$-quasiregular map.

\subsection*{Normal domains}
Let $g\colon D\to\R^n$ be nonconstant quasiregular. A domain $U$ with compact closure in $D$ is a \emph{normal domain} if $g(\partial U)=\partial g(U)$. In that case $g|_U\colon U\to g(U)$ is proper. For $y_0\in D$ and small $\rho>0$, the $y_0$-component $U(y_0,g,\rho)$ of $g^{-1}(B(g(y_0),\rho))$ is a normal domain with $g(U(y_0,g,\rho))=B(g(y_0),\rho)$ and $\cl U\cap g^{-1}(g(y_0))=\{y_0\}$, its diameter tends to $0$ with $\rho$, and every point of $B(g(y_0),\rho)$ has exactly $i(y_0,g)$ preimages in it, counted with index. If $U$ is a normal domain and $V\subset g(U)$ is a domain, then every component of $U\cap g^{-1}(V)$ is a normal domain which $g$ maps onto $V$. See \cite[I.4]{Ri}.

\subsection*{Capacity}
A condenser is a pair $E=(A,C)$ with $A\subset\R^n$ open and $C\subset A$ compact and nonempty, and $\cp E$ is its conformal capacity. It equals the $n$-modulus of the family of paths in $A$ which start in $C$ and tend to $\partial A$ \cite[II.10]{Ri}. Capacity increases if $C$ is enlarged or $A$ is made smaller, and $\cp(B(x,t'),\cl B(x,t))=\omega_{n-1}(\log(t'/t))^{1-n}$, where $\omega_{n-1}$ is the $(n-1)$-dimensional measure of the unit sphere $\Sph^{n-1}$. Let $g\colon D\to\R^n$ be nonconstant quasiregular with $K_O(g),K_I(g)\le K$, and let $E=(A,C)$ be a condenser with $\cl A$ compact in $D$. Write $g(E)=(g(A),g(C))$ and $N(g,A)=\sup_x\#(A\cap g^{-1}(x))$. Then
\begin{equation}\label{eq:KOKI}
\cp g(E)\le K\,\cp E,\qquad\text{and}\qquad\cp E\le K\,N(g,A)\,\cp g(E)\ \text{ if $A$ is a normal domain},
\end{equation}
see \cite[II.10]{Ri}. The second inequality is false for general condensers. If $E$ and $F$ are disjoint continua in $\R^n$ and $\Gamma(E,F)$ is the family of paths joining them, then
\begin{equation}\label{eq:loewner}
M(\Gamma(E,F))\ \ge\ \phi_n\Bigl(\frac{\dist(E,F)}{\min\{\diam E,\diam F\}}\Bigr),
\end{equation}
where $\phi_n\colon(0,\infty)\to(0,\infty)$ is decreasing and $\phi_n(t)\to\infty$ as $t\to0$ \cite[\S\S10--11]{Va}, \cite[Ch.~8]{He}. Replacing $\phi_n(t)$ by $\min\{\phi_n(t),1/t\}$ we may and do assume that also $\phi_n(t)\to0$ as $t\to\infty$.

\begin{lemma}\label{lem:ring}
Let $A\subset\R^n$ be a bounded domain with $\R^n\setminus A$ connected, and let $C\subset A$ be a continuum with more than one point. Then
\[
\cp(A,C)\ \ge\ \phi_n\Bigl(\frac{\dist(C,\partial A)}{\diam C}\Bigr).
\]
\end{lemma}

\begin{proof}
Let $F=\R^n\setminus A$ and let $x_F\in F$ with $\dist(x_F,C)=\dist(C,F)=\dist(C,\partial A)$. The set $F\cup\{\infty\}$ is a continuum in $\Sph^n$, so the component $F'$ of $F\cap\cl B(x_F,\diam C)$ containing $x_F$ meets $S(x_F,\diam C)$. Thus $F'$ is a continuum with $\diam F'\ge\diam C$ and $\dist(C,F')=\dist(C,\partial A)$. Every path joining $C$ to $F'$ has a subpath in $A$ which starts in $C$ and tends to $\partial A$, so $M(\Gamma(C,F'))\le\cp(A,C)$, and \eqref{eq:loewner} gives the claim.
\end{proof}

\subsection*{Uniformly quasiregular maps}
Let $f$ be uqr of degree $d\ge2$ with dilatation bound $K$, and let $q=q(n,K)$. Then $J=\J(f)$ is nonempty, perfect and completely invariant, and $\J(f^M)=\J(f)$ for $M\ge1$ \cite{IM,HMM,OP}. By Montel's theorem, if $W$ is open and meets $J$, then
\[
\Sph^n\setminus\bigcup_{k\ge0}f^k(W)\ \text{has at most $q$ points.}
\]
Let $\cE(f)$ be the exceptional set of points whose backward orbit $O^-(x)=\bigcup_{m\ge0}f^{-m}(x)$ is finite.

\begin{lemma}\label{lem:exc}
The set $\cE(f)$ is finite and is contained in $\F(f)$, and $O^-(x)$ is dense in $J$ for every $x\in J$.
\end{lemma}

This is standard, see \cite[Theorem 1 and Lemma 3.4]{OP}, and also \cite{IM,HMM,FN}. For the inclusion $\cE(f)\subset\F(f)$, note that $f$ permutes the finite backward invariant set $\cE(f)$. So each of its points is the only preimage of its image, and is fixed by some iterate of $f$ with local index at least two. Such a point is a superattracting fixed point of that iterate by \cite[Theorem III.4.7]{Ri}, see also \cite[Section 4.1]{HMM}, and so it lies in $\F(f)$.

The next lemma is also standard, compare \cite{HMM} and \cite[Section 4.4]{FN}. 

\begin{lemma}\label{lem:repfix}
Let $M\ge1$, let $V$ and $B$ be Euclidean balls with $\cl V\subset B$, and suppose that $f^M$ is injective on $V$ and $f^M(V)\supset B$. Then $f^M$ has a repelling fixed point in $V$, and this point lies in $\J(f)$.
\end{lemma}

\section{Rescaling limits}\label{sec:rl}

Throughout, $f$ is uqr of degree $d\ge2$ on $\Sph^n$, $K$ bounds the dilatations of all its iterates, $q=q(n,K)$ and $J=\J(f)$. Recall the notion of rescaling limits from Definition \ref{def:rl}.

\begin{lemma}\label{lem:rlbasic}
\begin{enumerate}[label=\textup{(\roman*)}]
\item Every $a\in J\cap\R^n$ has a rescaling limit.
\item A rescaling limit is $K$-quasiregular, and in Definition~\ref{def:rl} necessarily $N_j\to\infty$.
\item Let $g=\lim f^{N_j}(a_j+r_jy)$ be a rescaling limit at $a$ and write $G_j(y)=f^{N_j}(a_j+r_jy)$. If $g(y)\in J$, then for every ball $B$ as in Lemma~\ref{lem:deg} and all large $j$, every $y'\in B$ with $G_j(y')=g(y)$ satisfies $a_j+r_jy'\in J$, and $a_j+r_jy'\to a$.
\end{enumerate}
\end{lemma}

\begin{proof}
(i) The family $\{f^k\}$ is not normal at $a$, so this is Zalcman's lemma. (ii) The maps $y\mapsto f^{N_j}(a_j+r_jy)$ are $K$-quasiregular, and the limit is nonconstant. If $N_j=N$ along a subsequence, the limit would be the constant $f^N(a)$. (iii) $f^{N_j}(a_j+r_jy')=g(y)\in J$ and $J$ is completely invariant, and $y'$ is bounded.
\end{proof}

In the plane, Nevanlinna theory gives a quantitative bound on how much a meromorphic function can be branched. If every $a_k$-point of a nonconstant meromorphic function on $\mathbb{C}$ has multiplicity at least $m_k$, then $\sum_k(1-1/m_k)\le2$ \cite{Hay}. For the Zalcman functions of a rational map $R$, Steinmetz \cite[Theorem 14]{Ste} shows more: the ramification is carried by the forward orbit of the critical points of $R$, and the ramification indices are positive rational numbers which depend only on $R$ and add up to $2$, where omitted values are counted with index $1$. The next lemma is a qualitative substitute for quasiregular maps of $\R^n$ with a fixed dilatation bound. When $n\ge3$ and $E$ contains a continuum with more than one point, a statement of this kind also follows from the classical bound on the infimum of the local index over a continuum in the branch set \cite[Corollary III.5.9]{Ri}, applied to a continuum with more than one point in the preimage of the given one. The point of the lemma is that $E$ may be totally disconnected, as $\J(f)$ can be.

\begin{lemma}[bounded index]\label{lem:bounded}
Let $E\subset\Sph^n$ be a set with more than $q$ points. There is no sequence of nonconstant $K$-quasiregular maps $g_s\colon\R^n\to\Sph^n$, $s\ge1$, with
\[
m_s:=\inf\{i(y,g_s):\ y\in g_s^{-1}(E)\}\ \to\ \infty .
\]
\end{lemma}

\begin{proof}
Suppose there is. Let $\delta_0>0$ be half the chordal diameter of $\Sph^n$. Each $g_s$ omits at most $q$ points, so there are $u_s\ne v_s$ in $\R^n$ with $\chi(g_s(u_s),g_s(v_s))\ge\delta_0$. Let $\beta_s$ be an orientation preserving similarity of $\R^n$ with $\beta_s(0)=u_s$ and $\beta_s(e_1)=v_s$, and put $h_s=g_s\circ\beta_s$. Then $h_s$ is $K$-quasiregular, $\chi(h_s(0),h_s(e_1))\ge\delta_0$, and $i(y,h_s)\ge m_s$ for all $y\in h_s^{-1}(E)$.

We claim that there are $s_k\to\infty$, orientation preserving similarities $\gamma_k$ and a nonconstant $K$-quasiregular map $\Phi\colon\R^n\to\Sph^n$ with $\Phi_k:=h_{s_k}\circ\gamma_k\to\Phi$ locally uniformly on $\R^n$. If the family $\{h_s\}$ is normal on $\R^n$, a subsequence converges locally uniformly to a limit $\Phi$ with $\chi(\Phi(0),\Phi(e_1))\ge\delta_0$, which is therefore nonconstant, and we take $\gamma_k=\id$. Otherwise it is not normal at some point $y^*$, and Zalcman's lemma gives indices $s_k$, points $y_k\to y^*$ and $t_k\to0^+$ with $h_{s_k}(y_k+t_ky)\to\Phi(y)$, $\Phi$ nonconstant. No index $s$ occurs infinitely often among the $s_k$, since along such a subsequence the limit would be the constant $h_s(y^*)$. So after passing to a subsequence $s_k\to\infty$.

By Rickman's theorem $\Phi$ takes a value $c\in E$, say $\Phi(y)=c$. By Lemma~\ref{lem:deg} with $c_j=c$, for large $k$ the number $i(y,\Phi)$ is a nonempty sum of indices $i(y',\Phi_k)$ at points $y'\in\Phi_k^{-1}(c)$, and each of these is at least $m_{s_k}$, because a similarity does not change local indices. So $i(y,\Phi)\ge m_{s_k}\to\infty$, which is a contradiction.
\end{proof}

\section{Rescaling a quasiregular map along normal domains}\label{sec:tau}

The next proposition is not dynamical. It produces a ``tangent map'' of a quasiregular map $g$ near a point $y_0$, which may be a branch point, when the centres and the scales are prescribed in the target.

\begin{proposition}\label{prop:tau}
Let $g\colon\R^n\to\Sph^n$ be a nonconstant $K$-quasiregular map, and let $y_0\in\R^n$ with $c=g(y_0)\ne\infty$. Let $c_j\to c$ in $\R^n$ and $\rho_j\to0^+$. Then, after passing to a subsequence, there are points $y_j\to y_0$ with $g(y_j)=c_j$ and numbers $s_j\to0^+$ such that the maps
\[
\tau_j(y)=\frac{g(y_j+s_jy)-c_j}{\rho_j}
\]
converge locally uniformly on $\R^n$ to a nonconstant $K$-quasiregular map $\tau\colon\R^n\to\R^n$ with $\tau(\R^n)=\R^n$. Every point of $\R^n$ has at most $i(y_0,g)$ preimages under $\tau$, counted with local index, and $\tau$ is of polynomial type, that is, $|\tau(y)|\to\infty$ as $|y|\to\infty$.
\end{proposition}

\begin{proof}
Choose a ball $B^*=B(y_0,r^*)$ on whose closure $g$ is finite, and $\rho_0>0$ so small that $U_0=U(y_0,g,\rho_0)$ is a normal neighbourhood of $y_0$ with $\cl{U_0}\subset B^*$. Put $N=i(y_0,g)$, so that $N(g,U_0)\le N$. Discard the finitely many $j$ with $|c_j-c|\ge\rho_0/2$ or $\rho_j\ge\rho_0/4$. Since $g(U_0)=B(c,\rho_0)$ we can choose $y_j\in U_0$ with $g(y_j)=c_j$, and $y_j\to y_0$, because every limit point of $(y_j)$ lies in $\cl{U_0}\cap g^{-1}(c)=\{y_0\}$. For $0<t\le\rho_0/2$ let $D_j(t)$ be the component of $g^{-1}(B(c_j,t))\cap U_0$ containing $y_j$. By the last statement in the paragraph on normal domains in Section~\ref{sec:prelim}, applied to $U=U_0$ and $V=B(c_j,t)$, it is a normal domain with
\[
g(D_j(t))=B(c_j,t),\qquad g(\partial D_j(t))=S(c_j,t),\qquad \cl{D_j(t)}\subset D_j(t')\subset U_0\quad(t<t').
\]
For the inclusion, note first that $\cl{D_j(t)}\subset U_0$ as the closed ball $\cl B(c_j,t)$ lies in $B(c,\rho_0)$, while $g$ maps $\partial U_0$ into $S(c,\rho_0)$. So $\cl{D_j(t)}$ is a connected subset of $U_0$ which contains $y_j$ and is mapped into $B(c_j,t')$. Let
\[
L_j(t)=\max\{|y-y_j|:y\in\cl{D_j(t)}\},\qquad l_j(t)=\dist(y_j,\partial D_j(t)).
\]

\emph{Step 1: $\R^n\setminus D_j(t)$ is connected.} This is the maximum principle argument which is used for normal neighbourhoods, compare \cite[Lemma 2.9]{MRV} and \cite[I.4.9]{Ri}. Here the domains are not centred at a preimage of the centre of the ball, so we give the details. Write $D=D_j(t)$, let $F_\infty$ be the unbounded component of $\R^n\setminus D$, and put $\widehat D=\R^n\setminus F_\infty$. Then $\widehat D$ is open and contains $D$, and $\widehat D\subset B^*$ because $\R^n\setminus B^*$ is a connected unbounded subset of $\R^n\setminus D$. It is connected as a component $\Omega_0$ of $\R^n\setminus D$ meets $\partial D$, since a segment from a point of $\Omega_0$ to a point of $D$ first meets $\cl D$ at a point of $\partial D$ which lies in $\Omega_0$. So $D\cup\Omega_0$ is connected. Moreover $\partial\widehat D\subset\partial D$: a point of $\partial\widehat D=\partial F_\infty$ which is not in $\cl D$ has a ball about it contained in $\R^n\setminus D$, hence in $F_\infty$, which is impossible. So $|g-c_j|=t$ on $\partial\widehat D$. The continuous function $|g-c_j|$ attains its maximum over the compact set $\cl{\widehat D}$ at some point. This point is not in the open set $\widehat D$, because $g$ is an open map. Hence $|g-c_j|<t$ on $\widehat D$. In particular $\widehat D$ is a connected subset of $g^{-1}(B(c,\rho_0))$ which meets $U_0$, so $\widehat D\subset U_0$. Thus $\widehat D$ is a connected subset of $g^{-1}(B(c_j,t))\cap U_0$ containing $y_j$, so $\widehat D\subset D$, and $F_\infty=\R^n\setminus D$.

\emph{Step 2: size estimates.} Let $0<t<t'\le\rho_0/2$ and $\lambda=t'/t$. Let $E$ be the condenser $(D_j(t'),\cl{D_j(t)})$. Its image is
\[
g(E)=\bigl(B(c_j,t'),\cl B(c_j,t)\bigr),
\]
and $D_j(t')$ is a normal domain with $N(g,D_j(t'))\le N$. So by \eqref{eq:KOKI}
\begin{equation}\label{eq:capE}
\frac{\omega_{n-1}}{K}(\log\lambda)^{1-n}\ \le\ \cp E\ \le\ KN\,\omega_{n-1}(\log\lambda)^{1-n}.
\end{equation}
Define $\psi(\lambda)=\inf\{x>0:\phi_n(x)\le KN\omega_{n-1}(\log\lambda)^{1-n}\}$ for $\lambda>1$. Since $\phi_n$ is positive and decreasing, with $\phi_n(x)\to\infty$ as $x\to0$ and $\phi_n(x)\to0$ as $x\to\infty$, the function $\psi$ is finite, positive and non-decreasing, and $\psi(\lambda)\to\infty$ as $\lambda\to\infty$. It depends only on $n$, $K$ and $N$. By Step~1 and Lemma~\ref{lem:ring}, applied to $A=D_j(t')$ and $C=\cl{D_j(t)}$, and since $\diam C\ge L_j(t)$,
\begin{equation}\label{eq:E1}
\dist\bigl(\cl{D_j(t)},\partial D_j(t')\bigr)\ \ge\ \psi(\lambda)\,L_j(t).
\end{equation}
In particular $l_j(t')\ge\psi(\lambda)L_j(t)$. On the other hand, if $l_j(t')>L_j(t)$ then $B(y_j,l_j(t'))\subset D_j(t')$ and $\cl{D_j(t)}\subset\cl B(y_j,L_j(t))$, so by monotonicity of capacity and the lower bound in \eqref{eq:capE},
\[
\frac{\omega_{n-1}}{K}(\log\lambda)^{1-n}\le\omega_{n-1}\Bigl(\log\frac{l_j(t')}{L_j(t)}\Bigr)^{1-n},
\]
that is,
\begin{equation}\label{eq:E2}
l_j(t')\le\lambda^{\beta}L_j(t),\qquad\beta=K^{1/(n-1)},
\end{equation}
which also holds trivially if $l_j(t')\le L_j(t)$. Combining \eqref{eq:E1} for the pair $(t',2t')$ with \eqref{eq:E2} for the pair $(t,2t')$, for $2t'\le\rho_0/2$,
\begin{equation}\label{eq:E3}
L_j(t')\le\frac{l_j(2t')}{\psi(2)}\le\frac{(2\lambda)^\beta}{\psi(2)}\,L_j(t).
\end{equation}

\emph{Step 3: normalisation.} Put $s_j=L_j(\rho_j)$. Let $0<\epsilon<\rho_0$. The set $g^{-1}(B(c,\epsilon))\cap U_0$ is connected, because each of its components is mapped onto $B(c,\epsilon)$ and $y_0$ is the only preimage of $c$ in $U_0$. So it equals $U(y_0,g,\epsilon)$. Since $c_j\to c$ and $\rho_j\to0$, we have $B(c_j,\rho_j)\subset B(c,\epsilon)$ and hence $D_j(\rho_j)\subset U(y_0,g,\epsilon)$ for large $j$. As the diameter of $U(y_0,g,\epsilon)$ tends to $0$ with $\epsilon$, it follows that $s_j\to0$. Define $\tau_j$ as in the statement. It is $K$-quasiregular on $(U_0-y_j)/s_j$, and these sets exhaust $\R^n$. For $1<R\le\rho_0/(4\rho_j)$ let $\widehat D_j(R)=(D_j(R\rho_j)-y_j)/s_j$. Then $\tau_j$ maps $\widehat D_j(R)$ onto $B(0,R)$, and by \eqref{eq:E1} and \eqref{eq:E3} with $t=\rho_j$, $t'=R\rho_j$,
\begin{equation}\label{eq:exhaust}
B(0,\psi(R))\ \subset\ \widehat D_j(R)\ \subset\ \cl B\bigl(0,C_1R^\beta\bigr),\qquad C_1=2^\beta/\psi(2),
\end{equation}
Given $M$, choose $R$ with $\psi(R)>M$. Then $|\tau_j|<R$ on $B(0,M)$ for all large $j$. So the $\tau_j$ are locally uniformly bounded, hence form a normal family, and after passing to a subsequence $\tau_j\to\tau$ locally uniformly on $\R^n$, where $\tau\colon\R^n\to\R^n$ is $K$-quasiregular or constant.

We have $\tau_j(0)=0$. The maximum defining $L_j(\rho_j)$ is attained at a point of $\partial D_j(\rho_j)$, so there is $y_j'$ with $|y_j'|=1$ and $|\tau_j(y_j')|=1$. Passing to the limit, $\tau(0)=0$ and $|\tau(y')|=1$ for some $|y'|=1$, so $\tau$ is not constant. Next let $w\in\R^n$ and $R>\max\{|w|,1\}$. For large $j$ there is $y^w_j\in\widehat D_j(R)\subset\cl B(0,C_1R^\beta)$ with $\tau_j(y^w_j)=w$, and a limit point $y^w$ of these satisfies $\tau(y^w)=w$. So $\tau$ is onto.

It remains to bound the multiplicity. Let $w\in\R^n$ and let $x_1,\dots,x_m$ be distinct points of $\tau^{-1}(w)$. Choose disjoint balls $B_i$ centred at $x_i$ with $\tau^{-1}(w)\cap\cl{B_i}=\{x_i\}$. By Lemma~\ref{lem:deg} with the constant sequence $w$, applied on a ball which contains all the $\cl{B_i}$, for large $j$ the indices $i(y',\tau_j)$ of the points $y'\in B_i$ with $\tau_j(y')=w$ add up to $i(x_i,\tau)$. For large $j$ the points $y_j+s_jy'$ obtained in this way lie in $U_0$. They are distinct, $g$ maps them to the point $c_j+\rho_jw$ of $B(c,\rho_0)$, and $i(y_j+s_jy',g)=i(y',\tau_j)$. Every point of $B(c,\rho_0)$ has exactly $N$ preimages in $U_0$, counted with index. Hence $\sum_ii(x_i,\tau)\le N$. In particular $\tau$ takes no value infinitely often. By the big Picard theorem for quasiregular maps, see for example \cite[Theorem 2.6]{OP}, the point $\infty$ is not an essential singularity of $\tau$. Thus $\tau$ has a limit at $\infty$ in $\Sph^n$, and this limit is $\infty$ because $\tau$ is unbounded.
\end{proof}

\begin{remark}
\label{rem:model}
Let $n=2$ and $g(z)=z^N$ with $N\ge2$, and take $y_0=0$, so that $c=0$. The outcome depends on how $|c_j|$ compares with $\rho_j$. If $c_j=0$ for all $j$, then $y_j=0$, $s_j=\rho_j^{1/N}$ and $\tau(y)=y^N$. If $|c_j|/\rho_j\to\infty$, then $y_j$ is an $N$th root of $c_j$, the scale $s_j$ is comparable to $\rho_j/|g'(y_j)|$, and after passing to a subsequence $\tau$ is a rotation, so the branch point of $g$ is not seen. If $|c_j|/\rho_j$ tends to a positive finite limit $\lambda$, then $s_j$ is comparable to $\rho_j^{1/N}$ and after passing to a subsequence $\tau(y)=(a+\kappa y)^N-a^N$ with $|a|=\lambda^{1/N}$ and $\kappa>0$, a polynomial of degree $N$ whose critical point is not at $0$. In the terminology of \cite{Ste} for rational maps, a Zalcman function at $c$ which is defined by centres $c_j$ and scales $\rho_j$ is of the first kind if $|c_j-c|/\rho_j$ is bounded along a subsequence, and of the second kind if this ratio tends to infinity. Compare \cite[Theorem 9]{Ste}, where the rational map itself plays the role of $g$.
\end{remark}

\section{Composition of rescaling limits and the proof of Theorem~\ref{thm:unram}}\label{sec:double}

To build towards the proof of Theorem~\ref{thm:unram}, we first show that a composition of rescaling limits is a rescaling limit.

\begin{lemma}\label{lem:comp}
Let $g$ be a rescaling limit of $f$ at $a$, let $y_0\in\R^n$ with $c=g(y_0)\in J\setminus\{\infty\}$, and let $h=\lim f^{l_j}(c_j+\rho_jw)$ be a rescaling limit of $f$ at $c$. Let $y_j$, $s_j$, $\tau_j$ and $\tau$ be given by Proposition~\ref{prop:tau} for $g$, $y_0$, $(c_j)$ and $(\rho_j)$, after passing to a subsequence. Then
\[
f^{l_j}\bigl(g(y_j+s_jy)\bigr)\ \to\ h(\tau(y))\qquad\text{locally uniformly on }\R^n,
\]
and $\tilde g=h\circ\tau$ is a rescaling limit of $f$ at $a$. Moreover $i(y,\tilde g)=i(y,\tau)\,i(\tau(y),h)$ for all $y\in\R^n$.
\end{lemma}

\begin{proof}
Write $h_j(w)=f^{l_j}(c_j+\rho_jw)$, so that $h_j\to h$ locally uniformly on $\R^n$. Where $\tau_j$ is defined, $g(y_j+s_jy)=c_j+\rho_j\tau_j(y)$, so $f^{l_j}(g(y_j+s_jy))=h_j(\tau_j(y))$. On a compact set $Q\subset\R^n$ the maps $\tau_j$ converge uniformly to $\tau$, their images lie in a compact set $Q'$, on which $h_j\to h$ uniformly, and $h$ is uniformly continuous on $Q'$. Hence $h_j\circ\tau_j\to h\circ\tau$ uniformly on $Q$. The map $\tilde g=h\circ\tau$ is nonconstant because $\tau$ is onto and $h$ is nonconstant.

Let $g=\lim_kG_k$ with $G_k(y)=f^{N_k}(a_k+r_ky)$, $a_k\to a$, $r_k\to0$. For each $j$, the map $f^{l_j}$ is uniformly continuous on $\Sph^n$ and $G_k\to g$ uniformly on the compact set $\{y_j+s_jy:|y|\le j\}$, so there is $k(j)\ge j$ with
\[
\sup_{|y|\le j}\chi\Bigl(f^{l_j}\bigl(G_{k(j)}(y_j+s_jy)\bigr),\,f^{l_j}\bigl(g(y_j+s_jy)\bigr)\Bigr)<\frac1j .
\]
Therefore $f^{l_j+N_{k(j)}}(a'_j+r'_jy)\to\tilde g(y)$ locally uniformly on $\R^n$, where $a'_j=a_{k(j)}+r_{k(j)}y_j\to a$ and $r'_j=r_{k(j)}s_j\to0$. So $\tilde g$ is a rescaling limit at $a$. The index formula is the multiplicativity of the local index.
\end{proof}

Next, we prove a doubling property of rescaling limits.

\begin{proposition}\label{prop:double}
Let $A\subset J\setminus\{\infty\}$ be a nonempty relatively open subset of $J$ and let $A_0\subset A$ be dense in $A$. Suppose that
\begin{equation}\label{eq:H}
i(w,h)\ge2\quad\text{for every }c\in A_0,\text{ every rescaling limit $h$ at $c$ and every }w\in h^{-1}(A).
\end{equation}
Let $a\in A_0$ and let $g$ be a rescaling limit at $a$ such that $i(y,g)\ge m$ for all $y\in g^{-1}(A)$. Then there is a rescaling limit $\tilde g$ at $a$ such that $i(y,\tilde g)\ge2m$ for all $y\in\tilde g^{-1}(A)$.
\end{proposition}

\begin{proof}
The set $A$ is infinite, because $J$ is perfect, so $g$ takes a value in $A$ at some point $y_1$. As $g$ is open and $A$ is relatively open in $J$, for small $\epsilon>0$ the set $g(B(y_1,\epsilon))\cap J$ is a relatively open subset of $J$ contained in $A$ and containing $g(y_1)$. It contains a point $c\in A_0$. Let $y_0\in B(y_1,\epsilon)$ with $g(y_0)=c$. Let $h=\lim h_j$, $h_j(w)=f^{l_j}(c_j+\rho_jw)$, be a rescaling limit at $c$ (Lemma~\ref{lem:rlbasic}(i)), and let $\tau_j\to\tau$ and $\tilde g=h\circ\tau$ be as in Lemma~\ref{lem:comp}.

Let $y^*\in\R^n$ with $\tilde g(y^*)\in A$, and put $w^*=\tau(y^*)$ and $b=h(w^*)=\tilde g(y^*)\in A$. By \eqref{eq:H}, $i(w^*,h)\ge2$. We show that $i(y^*,\tau)\ge m$. Then $i(y^*,\tilde g)=i(y^*,\tau)\,i(w^*,h)\ge2m$.

By Lemma~\ref{lem:deg} for $h_j\to h$ at $w^*$ with the constant sequence $b$, there are $w_j\to w^*$ with $h_j(w_j)=b$ for large $j$. Then $f^{l_j}(c_j+\rho_jw_j)=b\in J$, so $c_j+\rho_jw_j\in J$. Also $c_j+\rho_jw_j\to c\in A$, so $c_j+\rho_jw_j\in A$ for large $j$, as $A$ is relatively open in $J$. The maps $\tau_j$ are defined on any given ball for large $j$. By Lemma~\ref{lem:deg} for $\tau_j\to\tau$ at $y^*$ with the sequence $w_j\to w^*=\tau(y^*)$, for large $j$ the index $i(y^*,\tau)$ is a nonempty sum of indices $i(y',\tau_j)$ over points $y'$ with $\tau_j(y')=w_j$. For such $y'$ the point $x'=y_j+s_jy'$ satisfies $g(x')=c_j+\rho_jw_j\in A$, so $i(x',g)\ge m$ by hypothesis, and $i(y',\tau_j)=i(x',g)$ because $\tau_j$ is $g$ composed with similarities. Hence $i(y^*,\tau)\ge m$.
\end{proof}

Now we are in a position to establish Theorem~\ref{thm:unram}.

\begin{proof}[Proof of Theorem~\ref{thm:unram}]
Suppose the conclusion fails for $A$ and $A_0$. This is exactly \eqref{eq:H}. Fix $a\in A_0$ and a rescaling limit $g_1$ at $a$. By \eqref{eq:H}, $i(\cdot,g_1)\ge2$ on $g_1^{-1}(A)$. Applying Proposition~\ref{prop:double} repeatedly we obtain rescaling limits $g_s$ at $a$, $s\ge1$, with $i(\cdot,g_s)\ge2^s$ on $g_s^{-1}(A)$. These are nonconstant $K$-quasiregular maps of $\R^n$ into $\Sph^n$ by Lemma~\ref{lem:rlbasic}(ii), and $A$ is infinite. This contradicts Lemma~\ref{lem:bounded} with $E=A$.
\end{proof}

\section{The branch set in the Julia set: proof of Theorem~\ref{thm:branch}}\label{sec:branch}

\begin{lemma}\label{lem:open}
Let $k\ge1$ and $\varphi=f^k|_J\colon J\to J$. Then $\varphi$ is a continuous open surjection with fibres of at most $d^k$ points. If $S\subset J$ is closed and nowhere dense in $J$, then $\varphi^{-1}(S)$ and $\varphi(S)$ are closed and nowhere dense in $J$.
\end{lemma}

\begin{proof}
If $U\subset\Sph^n$ is open, then $f^k(U\cap J)=f^k(U)\cap J$ by complete invariance, so $\varphi$ is open. It is onto with fibres of at most $d^k$ points. If $\varphi^{-1}(S)$ contained a nonempty relatively open set $O$, then $S$ would contain the relatively open set $\varphi(O)$.

Suppose that the closed set $\varphi(S)$ contains a nonempty relatively open set $O$. Let $\nu(x)=\#\varphi^{-1}(x)$. Since $\varphi$ is open, $\nu$ is lower semicontinuous: if $y_1,\dots,y_r$ are distinct preimages of $x$ with pairwise disjoint relatively open neighbourhoods $N_i$, then every point of $\bigcap_i\varphi(N_i)$ has at least $r$ preimages. Let $r$ be the maximum of $\nu$ on $O$, and let $x\in O$ with $\nu(x)=r$, with preimages $y_i$ and neighbourhoods $N_i$ as above. By compactness there is a relatively open neighbourhood $O_2\subset O\cap\bigcap_i\varphi(N_i)$ of $x$ with $\varphi^{-1}(O_2)\subset\bigcup_iN_i$. Every $x'\in O_2$ has at least one preimage in each $N_i$ and at most $r$ preimages in all, so exactly one in each $N_i$. Hence $\varphi_i=\varphi|_{N_i\cap\varphi^{-1}(O_2)}$ is a continuous open bijection onto $O_2$, that is, a homeomorphism. Then $\varphi(S)\cap O_2=\bigcup_{i=1}^r\varphi_i(S\cap N_i\cap\varphi^{-1}(O_2))$ is a finite union of relatively closed nowhere dense subsets of $O_2$, so it is not all of $O_2$. This contradicts $O_2\subset O\subset\varphi(S)$.
\end{proof}

\begin{proof}[Proof of Theorem~\ref{thm:branch}]
(a) Suppose that $\Br_f\cap J$, which is closed, is not nowhere dense in $J$. Then there is a nonempty relatively open $A\subset J\setminus\{\infty\}$ with $A\subset\Br_f$. We verify \eqref{eq:H} with $A_0=A$, which contradicts Theorem~\ref{thm:unram}. Let $c\in A$, let $h=\lim h_j$, $h_j(w)=f^{l_j}(c_j+\rho_jw)$, be a rescaling limit at $c$, and let $w\in\R^n$ with $h(w)\in J$. By Lemma~\ref{lem:deg} with the constant sequence $h(w)$, for large $j$ the index $i(w,h)$ is a nonempty sum of indices $i(w',h_j)$ over points $w'$ with $h_j(w')=h(w)$. By Lemma~\ref{lem:rlbasic}(iii), for large $j$ these points satisfy $c_j+\rho_jw'\in J$ and $c_j+\rho_jw'\to c$, so $c_j+\rho_jw'\in A\subset\Br_f$. Since $l_j\ge1$,
\[
i(w',h_j)=i(c_j+\rho_jw',f^{l_j})\ge i(c_j+\rho_jw',f)\ge2 .
\]
So $i(w,h)\ge2$ for all $w\in h^{-1}(J)$, which is more than \eqref{eq:H}. Hence $\Br_f\cap J$ is nowhere dense in $J$. Now $\Br_{f^k}=\bigcup_{i=0}^{k-1}f^{-i}(\Br_f)$ and $f^{-i}(\Br_f)\cap J=(f^i|_J)^{-1}(\Br_f\cap J)$, so $\Br_{f^k}\cap J$ is closed and nowhere dense by Lemma~\ref{lem:open}.

(b) By complete invariance $J\cap f^k(\Br_{f^k})=f^k(\Br_{f^k}\cap J)$, which is closed and nowhere dense in $J$ by (a) and Lemma~\ref{lem:open}.

(c) Let $J_0=J\setminus\bigcup_{k\ge1}f^k(\Br_{f^k})$. By (b) and the Baire category theorem in the compact space $J$, the set $J_0$ is dense in $J$. If $a\in J_0$ and $f^m(b)=a$ with $m\ge1$, then $b\notin\Br_{f^m}$, so $i(b,f^m)=1$. The backward orbit $O^-(a)$ is dense in $J$ by Lemma~\ref{lem:exc}.
\end{proof}

\section{Proof of Theorem~\ref{thm:main}}\label{sec:main}

The argument in this section is the one in the proof of \cite[Lemma 4.2]{OP}, which in turn generalizes the argument of Schwick \cite{Sch}, see also \cite{Ba,BD}. We give the details because Section~\ref{sec:cons} uses the conclusion in a more precise form, with round balls inside a prescribed neighbourhood.

\begin{proposition}\label{prop:blowup}
Let $A\subset J\setminus\{\infty\}$ be a nonempty relatively open subset of $J$. Then there is a point $a\in A$ with the following property. For every $\epsilon_0>0$ there are an integer $M\ge1$ and Euclidean balls $V$ and $B$ with
\[
\cl V\subset B\subset B(a,\epsilon_0)
\]
such that $f^M$ is injective on $V$, the set $f^M(V)$ is a bounded subset of $\R^n$, and $f^M(V)\supset B$.
\end{proposition}

\begin{proof}
Let $J_0$ be as in Theorem~\ref{thm:branch}(c). The set $A\cap J_0$ is dense in $A$. By Theorem~\ref{thm:unram} with $A_0=A\cap J_0$ there are $a\in A\cap J_0$, a rescaling limit $h=\lim h_j$ at $a$, $h_j(y)=f^{N_j}(\alpha_j(y))$ with $\alpha_j(y)=a_j+r_jy$, and a point $w_1$ with $h(w_1)\in J$ and $i(w_1,h)=1$.

\emph{Step 1: a locally injective limit taking the value $a$.} Let $D$ be a ball centred at $w_1$ on which $h$ is injective. The open set $h(D)$ meets $J$, so it contains a point $b\in O^-(a)$, say $f^m(b)=a$ with $m\ge0$, and $i(b,f^m)=1$. Let $z_0\in D$ with $h(z_0)=b$. Then $\hat h=f^m\circ h$ is injective on a closed ball $\cl{D_1}$, $D_1=B(z_0,\delta)\subset D$, we have $\hat h(z_0)=a\in\R^n$, and we may take $\delta$ so small that $\hat h(\cl{D_1})$ is a bounded subset of $\R^n$. The maps $\hat h_j=f^{m+N_j}\circ\alpha_j$ converge to $\hat h$ uniformly on $\cl{D_1}$. In particular they are finite there for large $j$, and the convergence is uniform in the Euclidean metric.

\emph{Step 2: univalent blow-ups.} Let $\epsilon_0>0$ and let $D_2=B(z_0,\delta/2)$. Choose $\epsilon\in(0,\epsilon_0]$ with $B(a,2\epsilon)\subset\hat h(D_2)$, and let $\epsilon_1=\tfrac12\dist(\hat h(\cl{D_2}),\hat h(\partial D_1))$, which is positive because $\hat h$ is injective on $\cl{D_1}$. Let $j$ be so large that $|\hat h_j-\hat h|<\min\{\epsilon,\epsilon_1\}$ on $\cl{D_1}$ and $\alpha_j(\cl{D_2})\subset B(a,\epsilon)$. The latter is possible because $\alpha_j\to a$ uniformly on bounded sets.

(i) $\hat h_j$ is injective on $D_2$. Let $y\in D_2$ and $c'=\hat h_j(y)$. Then $\dist(c',\hat h(\cl{D_2}))<\epsilon_1$, so the straight line homotopy from $\hat h|_{\partial D_1}$ to $\hat h_j|_{\partial D_1}$ avoids $c'$, and $\deg(\hat h_j,D_1,c')=\deg(\hat h,D_1,c')\le1$, because $\hat h$ is injective on $\cl{D_1}$. By \eqref{eq:degsum}, $y$ is the only point of $D_1$ which $\hat h_j$ maps to $c'$.

(ii) $\hat h_j(D_2)\supset B(a,\epsilon)$. If $c'\in B(a,\epsilon)$, then $\dist(c',\hat h(\partial D_2))>\epsilon$, since $\hat h(\partial D_2)$ misses $B(a,2\epsilon)\subset\hat h(D_2)$. So the straight line homotopy on $\partial D_2$ avoids $c'$ and $\deg(\hat h_j,D_2,c')=\deg(\hat h,D_2,c')=1$.

\emph{Step 3: conclusion.} Let $V=\alpha_j(D_2)$ and $B=B(a,\epsilon)$. Then $V$ is a ball with $\cl V\subset B\subset B(a,\epsilon_0)$. On $V$ we have $f^{m+N_j}=\hat h_j\circ\alpha_j^{-1}$, which is injective by (i), and $f^{m+N_j}(V)=\hat h_j(D_2)$ is bounded and contains $B$ by (ii). So $M=m+N_j$ has the required properties.
\end{proof}

\begin{proof}[Proof of Theorem~\ref{thm:main}]
Let $A\subset J\setminus\{\infty\}$ be a nonempty relatively open subset of $J$. As $J$ is perfect, it suffices to find a repelling periodic point in $A$. Let $a\in A$ be given by Proposition~\ref{prop:blowup}, and choose $\epsilon_0>0$ with $B(a,\epsilon_0)\cap J\subset A$. With $M$, $V$ and $B$ as in the proposition, Lemma~\ref{lem:repfix} gives a repelling fixed point of $f^M$ in $V\cap J$, and $V\cap J\subset B(a,\epsilon_0)\cap J\subset A$.
\end{proof}

\section{Consequences}\label{sec:cons}

Throughout this section $f$ is as in Theorem~\ref{thm:main} and $J=\J(f)$.

\subsection*{Semigroups}

\begin{proof}[Proof of Corollary~\ref{cor:semigroup}]
Let $g\in G$. The iterates of $g$ belong to $G$, so $g$ is uniformly quasiregular, and it has degree at least two because it is not injective. By \cite[Proposition 4.4]{Fl19}, the union of the sets $\J(g)$, $g\in G$, is dense in $\J(G)$. By Theorem~\ref{thm:main}, the repelling periodic points of $g$ are dense in $\J(g)$. A repelling periodic point of $g$ of period $M$ is a repelling fixed point of $g^M\in G$, and it lies in $\J(g^M)=\J(g)\subset\J(G)$.
\end{proof}

\subsection*{Chaos on the Julia set}

\begin{corollary}\label{cor:chaos}
The map $f|_J\colon J\to J$ is topologically transitive, its periodic points are dense in $J$, and it has sensitive dependence on initial conditions. That is, $f|_J$ is chaotic in the sense of Devaney.
\end{corollary}

\begin{proof}
Let $U$ and $U'$ be nonempty relatively open subsets of $J$, and let $x\in U'$. By Lemma~\ref{lem:exc} the backward orbit of $x$ meets $U$, so $f^m(U)$ meets $U'$ for some $m\ge0$. This is transitivity. The periodic points of $f|_J$ are dense in $J$ by Theorem~\ref{thm:main}. Since $J$ is infinite, sensitive dependence follows from these two properties \cite{BBCDS}.
\end{proof}

By \cite[Satz 4.3.4]{Si04}, see also \cite[Theorem 1]{OP}, every point of $J$ is a limit of periodic points of $f$, and by \cite[Theorem 2]{OP} these can be taken in $J$ when $\F(f)$ is nonempty and connected. Theorem~\ref{thm:main} removes the hypothesis on the Fatou set.

\subsection*{Lower semicontinuity of the Julia set}

\begin{corollary}\label{cor:lsc}
Let $f_k$, $k\ge1$, be uniformly quasiregular maps of $\Sph^n$ which converge to $f$ uniformly on $\Sph^n$ in the chordal metric. Then for every $a\in\J(f)$ and every neighbourhood $N$ of $a$, the set $\J(f_k)$ meets $N$ for all sufficiently large $k$.
\end{corollary}

Recall that uniformly quasiregular maps are non-injective by our convention. No common bound for the dilatations of the maps $f_k$ and their iterates is assumed. Since $\J(f)$ is compact, the conclusion is equivalent to the following: for every $\epsilon>0$, the set $\J(f)$ lies in the chordal $\epsilon$-neighbourhood of $\J(f_k)$ for all sufficiently large $k$.

\begin{proof}
We may assume that $N$ is open. Since $J$ is perfect, there is a nonempty relatively open subset $A$ of $J$ with $A\subset N\setminus\{\infty\}$. Let $a'\in A$ be the point given by Proposition~\ref{prop:blowup}, choose $\epsilon_0>0$ with $B(a',\epsilon_0)\subset N$, and let $M$, $V$ and $B$ be as in that proposition. Write $g=f^M$ and let $\psi\colon B\to V$ be the inverse of $g|_V$ restricted to $B$.

Choose a ball $B_1$ concentric with $B$ such that $\cl V\subset B_1$ and $\cl{B_1}\subset B$. The set $\psi(\cl{B_1})$ is a compact subset of $V$, so there are balls $V_1$ and $V_2$ concentric with $V$ such that
\[
\psi(\cl{B_1})\subset V_1,\qquad \cl{V_1}\subset V_2,\qquad \cl{V_2}\subset V .
\]
Then $\cl{V_1}\subset B_1$, the map $g$ is injective on $\cl{V_2}$, and $g(V_1)\supset\cl{B_1}$. Put
\[
\eta_1=\tfrac12\dist\bigl(g(\cl{V_1}),g(\partial V_2)\bigr),\qquad \eta_2=\dist\bigl(\cl{B_1},g(\partial V_1)\bigr).
\]
Both are positive, because $g$ is injective on $\cl{V_2}$ and $\cl{B_1}\subset g(V_1)$.

The maps $g_k=f_k^M$ converge to $g$ uniformly on $\Sph^n$ in the chordal metric. This follows by induction on $M$ from the uniform continuity of $f$. As $g$ is bounded on $\cl{V_2}$, for all large $k$ the map $g_k$ is finite on $\cl{V_2}$ and $|g_k-g|<\min\{\eta_1,\eta_2\}$ there. For such $k$ we argue as in Step~2 of the proof of Proposition~\ref{prop:blowup}. If $y\in V_1$ and $c'=g_k(y)$, then $\dist(c',g(\partial V_2))>\eta_1$, so the straight line homotopy from $g|_{\partial V_2}$ to $g_k|_{\partial V_2}$ avoids $c'$ and $\deg(g_k,V_2,c')=\deg(g,V_2,c')\le1$. By \eqref{eq:degsum}, $y$ is the only point of $V_2$ which $g_k$ maps to $c'$, and so $g_k$ is injective on $V_1$. If $c'\in B_1$, then $\dist(c',g(\partial V_1))\ge\eta_2$, so the straight line homotopy on $\partial V_1$ avoids $c'$ and $\deg(g_k,V_1,c')=\deg(g,V_1,c')=1$. Hence $g_k(V_1)\supset B_1$.

Now Lemma~\ref{lem:repfix}, applied to the uniformly quasiregular map $f_k$ and the balls $V_1$ and $B_1$, gives a point of $\J(f_k)$ in $V_1\subset N$.
\end{proof}

\subsection*{Conical points}
Following Martin and Mayer \cite[Definition 3.1]{MM}, a point $x_0\in J\cap\R^n$ is a \emph{conical point} of $f$ if there are integers $k_i\ge1$ and numbers $\rho_i\to0^+$ such that the maps $y\mapsto f^{k_i}(x_0+\rho_iy)$ converge uniformly on the unit ball to a nonconstant quasiregular map into $\Sph^n$. In the terms of Definition~\ref{def:rl}, the centres of the rescaling are fixed at $x_0$, and the limit is only required to exist on a ball. See \cite[Section 3.2]{MM} and \cite{Ka} for comparisons, for rational maps, with other notions of conical point, in particular that of Lyubich and Minsky, for which the limit is required on the whole plane. It is remarked in \cite[Section 1.1]{MM} that a typical conical point is a repelling fixed point, and by \cite[Lemma 3.5]{MM} a conical point which is a fixed point is repelling.

\begin{corollary}\label{cor:conical}
The repelling periodic points given by Lemma~\ref{lem:repfix} are conical points of $f$. In particular the conical points of $f$ are dense in $\J(f)$.
\end{corollary}

The points of Lemma~\ref{lem:repfix} are repelling in the topological sense, and the proof below uses no linearization.

\begin{proof}
Let $M$, $V$, $B$, $\psi$ and $p$ be as in Lemma~\ref{lem:repfix} and its proof. So each $\psi^i\colon B\to V$ is $K$-quasiconformal, $\psi^i(p)=p$, $f^{Mi}\circ\psi^i=\id$ on $B$, and $\psi^i\to p$ uniformly on $B$. Fix $r>0$ with $B(p,2r)\subset B$. Quasiconformal maps are locally quasisymmetric \cite[Theorem 11.14]{He}: there is a homeomorphism $\eta\colon[0,\infty)\to[0,\infty)$, depending only on $n$ and $K$, such that
\[
|\psi^i(x)-p|\le\eta\Bigl(\frac{|x-p|}{|x'-p|}\Bigr)\,|\psi^i(x')-p|
\]
for all $i$ and all $x,x'\in B(p,r)$ with $x'\ne p$. Let
\[
\rho_i=\min\{|\psi^i(x)-p|:|x-p|=r/2\}.
\]
Then $\rho_i\to0$, and $B(p,\rho_i)\subset\psi^i(B(p,r/2))$, because $\psi^i(B(p,r/2))$ is a domain which contains $p$ and whose boundary is $\psi^i(S(p,r/2))$. Hence the maps
\[
F_i(y)=f^{Mi}(p+\rho_iy),\qquad |y|<1,
\]
take their values in $B(p,r/2)$. They are $K$-quasiregular and uniformly bounded, so they form a normal family, and a subsequence converges locally uniformly on the unit ball to a map $F$.

It remains to see that $F$ is not constant. Choose $\delta\in(0,r/2)$ with $\eta(2\delta/r)\le1/2$. Then $|\psi^i(x)-p|\le\rho_i/2$ whenever $|x-p|=\delta$, and therefore $\psi^i(B(p,\delta))\subset\cl B(p,\rho_i/2)$, because a bounded domain lies in the convex hull of its boundary. Applying $f^{Mi}$ we get
\[
F_i\bigl(\cl B(0,1/2)\bigr)\supset B(p,\delta)\qquad\text{for all }i.
\]
So the image under $F$ of $\cl B(0,1/2)$ has diameter at least $2\delta$, and $F$ is not constant. Finally, along the same subsequence the maps $y\mapsto f^{Mi}(p+\tfrac34\rho_iy)$ converge uniformly on the unit ball to the map $y\mapsto F(\tfrac34y)$, which is not constant because its image contains $F(\cl B(0,1/2))$. Thus $p$ is a conical point. The points $p$ obtained in this way are dense in $J$ by the proof of Theorem~\ref{thm:main}.
\end{proof}

\begin{remark}[Linearizers and the post-branch set]\label{rem:further}
(a) By \cite[Theorem 6.3]{HMM}, see also \cite{Fl15}, the dynamics of a uqr map can be linearized at a repelling fixed point $p$ of an iterate $f^M$. There are a quasiregular map $L\colon\R^n\to\Sph^n$, injective near $0$ with $L(0)=p$, and a uniformly quasiconformal homeomorphism $T$ of $\R^n$ with $T(0)=0$ and $T^{-k}\to0$ locally uniformly, such that $f^M\circ L=L\circ T$. Such a map $L$ is called a Poincar\'e linearizer. In \cite{HMM} repelling fixed points are defined through generalized derivatives, and it is stated there that this notion agrees with the topological one used here. Granted this, Theorem~\ref{thm:main} shows that every uqr map of degree at least two has Poincar\'e linearizers, at a dense set of points of $\J(f)$. The same theorem is applied to topologically repelling periodic points in the proof of \cite[Theorem 2]{OP}, where it gives a rescaling limit with all centres at the periodic point which is injective near the origin. Such a limit shows that the point is conical, and this is a second route to Corollary~\ref{cor:conical}.

(b) Theorem~\ref{thm:branch}(b) shows that the hypothesis $a\notin\bigcup_kf^k(\Br_{f^k})$, which appears in the criteria of \cite{OP}, holds for a dense set of $a\in\J(f)$. This is so even if $\J(f)$ is contained in the closure of $\bigcup_kf^k(\Br_{f^k})$, which is the case not covered by Siebert's theorem.
\end{remark}

\subsection*{Acknowledgements}
Parts of this work, including the drafting of some arguments, were carried out with the assistance of Claude, an AI system developed by Anthropic. The author has checked all arguments and takes full responsibility for the content.

\end{document}